\documentclass[11pt]{amsart}
\usepackage[T1]{fontenc}
\usepackage[letterpaper,margin=1.05in,headsep=0.24in]{geometry}
\usepackage{amsmath,amssymb}
\usepackage[expansion=false]{microtype}
\usepackage[hidelinks]{hyperref}
\hypersetup{pdftitle={Fusion categories without pivotal structures},pdfsubject={A Lagrangian algebra of dimension zero and a fusion category of rank 48},pdfdisplaydoctitle=true}
\newtheorem{theorem}{Theorem}[section]
\newtheorem{proposition}[theorem]{Proposition}
\newtheorem{lemma}[theorem]{Lemma}
\newcommand{\B}{\mathcal B}
\newcommand{\C}{\mathcal C}
\newcommand{\D}{\mathcal D}
\newcommand{\E}{\mathcal E}
\newcommand{\G}{\mathcal G}
\newcommand{\I}{\mathcal I}
\newcommand{\PP}{\mathcal P}
\newcommand{\Q}{\mathcal Q}
\newcommand{\W}{\mathcal W}
\newcommand{\Z}{\mathcal Z}
\newcommand{\CC}{\mathbb C}
\newcommand{\one}{\mathbf 1}
\newcommand{\id}{\operatorname{id}}
\newcommand{\rev}{\mathrm{rev}}
\newcommand{\spn}{\mathfrak{sp}}
\newcommand{\so}{\mathfrak{so}}
\newcommand{\fg}{\mathfrak g}
\DeclareMathOperator{\fp}{FPdim}
\DeclareMathOperator{\Irr}{Irr}
\DeclareMathOperator{\rk}{rk}
\DeclareMathOperator{\Hom}{Hom}
\DeclareMathOperator{\End}{End}
\newcommand{\arxiv}[1]{\href{https://arxiv.org/abs/#1}{arXiv:#1}}

\title[Fusion categories without pivotal structures]{Fusion categories without pivotal structures}
\date{}

\usepackage{etoolbox}
\makeatletter
\patchcmd{\@setauthors}{\MakeUppercase{\authors}}{\authors}{}{}
\makeatother

\begin{document}
\raggedbottom

\author[H. Lin]{Hanlin Lin\textsuperscript{a,*}}
\author[H. Zheng]{Hao Zheng\textsuperscript{b,c,*}}

\dedicatory{%
  \textsuperscript{a}Qiuzhen College, Tsinghua University,
  Beijing 100084, China\\[3pt]
  \textsuperscript{b}Institute for Applied Mathematics, Tsinghua University,
  Beijing 100084, China\\[3pt]
  \textsuperscript{c}Beijing Institute of Mathematical Sciences and Applications,
  Beijing 101408, China
}

\thanks{E-mail addresses:
  \nolinkurl{linhl24@mails.tsinghua.edu.cn}; \nolinkurl{haozheng@mail.tsinghua.edu.cn}.}

\begin{abstract}
We construct a fusion category over $\CC$ of rank $48$ which admits no pivotal structure. Its Drinfeld center has a unique pivotal structure, for which the induction of the unit has dimension zero. We obtain the corresponding Lagrangian algebra from the adjoint conformal embeddings for $\spn_6$ and $\fg_2$ at level $4$.
\end{abstract}
\maketitle

\section{Introduction}
A pivotal structure on a fusion category $\C$ is a monoidal natural isomorphism $\id_\C\to(-)^{**}$. Etingof, Nikshych, and Ostrik conjectured that every fusion category admits a pivotal structure \cite[Conj.~2.8]{ENO}. We give a counterexample over $\CC$.

\begin{theorem}\label{thm:main}
There exists a nondegenerate braided fusion category $\D$ with a unique pivotal structure $j$ and a Lagrangian algebra $A\in\D$ satisfying $d_j(A)=0$. The fusion category $\C=\D_A$ of right $A$-modules has rank $48$ and admits no pivotal structure.
\end{theorem}

Here $d_j$ denotes the left pivotal dimension. Under the equivalence $\D\simeq\Z(\C)$, the object $A$ corresponds to the induction of the unit. We show in Proposition~\ref{prop:obstruction} that a pivotal structure on $\C$ would give $A$ dimension $\dim(\C)>0$ for the induced pivotal structure on $\D$.

Our algebra $A$ is a sum of four terms indexed by $\mathbb Z/4\mathbb Z$. The odd terms come from a pair of Ising spin objects. Galois conjugation changes the dimension of one of them from $\sqrt2$ to $-\sqrt2$, so the odd terms cancel the even terms in $d_j(A)$.

\section{The induction of the unit}
Let $\D$ be a nondegenerate braided fusion category over $\CC$. A connected \'etale algebra $A$ in $\D$ is a commutative separable algebra with $\dim_\CC\Hom_\D(\one,A)=1$. It is Lagrangian if $\fp(A)^2=\fp(\D)$, where $\fp$ denotes Frobenius--Perron dimension. For a right $A$-module $(M,\mu)$ we use the left action $\mu c_{M,A}^{-1}$ in forming relative tensor products \cite[\S3.3]{DMNO}. We write $\D_A^0$ for the category of local modules, i.e., those for which $\mu c_{M,A}^{-1}=\mu c_{A,M}$.

\begin{proposition}\label{prop:obstruction}
Let $A$ be Lagrangian and $\C=\D_A$. Then $\rk(\C)=\dim_\CC\End_\D(A)$. If $\C$ admits a pivotal structure, there is a pivotal structure $j$ on $\D$ for which
\[
 d_j(A)=\dim(\C)>0 .
\]
\end{proposition}

\begin{proof}
The free module functor lifts to a braided equivalence $F\colon\D\to\Z(\C)$ \cite[Cor.~4.1]{DMNO}. Let $U\colon\Z(\C)\to\C$ be the forgetful functor and $I$ its right adjoint. Since $\one_\C=A$, we have natural isomorphisms
\[
 \Hom_{\Z(\C)}(F(X),I(\one_\C))
 \cong\Hom_\C(X\otimes A,A)\cong\Hom_\D(X,A).
\]
Thus $F(A)\cong I(\one_\C)$. Both adjoints of $U$ agree on objects by semisimplicity, so the induction formula \cite[Prop.~5.4]{ENO} gives
\begin{equation}\label{eq:induction}
 UI(\one_\C)\cong\bigoplus_{Y\in\Irr(\C)}Y\otimes Y^* ,
\end{equation}
where $\Irr(\C)$ is a set of representatives of the simple objects. By adjunction $\dim_\CC\End_\D(A)$ is the multiplicity of $\one_\C$ in \eqref{eq:induction}. Each summand contributes one copy, giving the rank formula.

A pivotal structure $p$ on $\C$ induces one on $\Z(\C)$ for which $U$ is pivotal \cite[\S1.10]{BV}. Transport it along $F$ to obtain $j$. Taking left dimensions in \eqref{eq:induction} gives
\[
 d_j(A)=\sum_{Y\in\Irr(\C)}d_p(Y)d_p(Y^*)
       =\sum_{Y\in\Irr(\C)}|Y|^2=\dim(\C)>0 .
\]
The global dimension is the sum of the squared norms $|Y|^2$ \cite[Thm.~2.3 and Prop.~2.9]{ENO}.
\end{proof}

\section{The category \texorpdfstring{$\D$}{D}}
Write $\W(\fg,k)$ for the Wess--Zumino--Witten category of $\widehat{\fg}$ at level $k$ with its standard positive spherical structure. Put
\[
 \B=\W(\spn_6,4),\qquad \G=\W(\fg_2,4),\qquad t=\exp(2\pi i/16).
\]
The simples $X_{abc}$ of $\B$ are labeled by $4\geq a\geq b\geq c\geq0$. The only nontrivial invertible is $J=X_{444}$, with $J\otimes X_{abc}\cong X_{4-c,4-b,4-a}$ \cite[\S3]{ORS}. The conformal weights are
\begin{equation}\label{eq:h}
 h_{abc}=\frac{a(a+6)+b(b+4)+c(c+2)}{32}.
\end{equation}
Since $h_{444}=3$, the object $J$ generates a Tannakian subcategory with regular algebra $T=\one\oplus J$. Let $\E=\B_T^0$.

Choose an automorphism $\gamma$ of $\CC$ with $\gamma(t)=t^3$. We use the superscript $\gamma$ for conjugation of the structure constants in a finite semisimple model and $\rev$ for reversal of the braiding. Set
\begin{equation}\label{eq:D}
 \D=\E^\gamma\boxtimes\E^\rev\boxtimes\G .
\end{equation}

\begin{lemma}\label{lem:unique}
The product of the transported spherical structure on $\E^\gamma$ and the positive spherical structures on $\E^\rev$ and $\G$ is the unique pivotal structure on $\D$.
\end{lemma}

\begin{proof}
For a connected \'etale algebra $R$ in a nondegenerate braided fusion category $\mathcal V$, the category $\mathcal V_R^0$ is nondegenerate. If $M$ is local with underlying object $U_R M$, then
\begin{equation}\label{eq:fp}
 \fp_{\mathcal V}(U_R M)=\fp_{\mathcal V}(R)\fp_{\mathcal V_R^0}(M)
\end{equation}
by \cite[Cor.~3.32]{DMNO} and \cite[proof of Lem.~3.5]{DNO}. If $\mathcal V$ has a positive spherical structure and $\theta_R=\id_R$, the local modules inherit the twist and a positive spherical structure \cite[Thms.~1.17 and 1.18]{KO}.

Suppose $M$ is a nonunit invertible object of $\E$. Its underlying object has Frobenius--Perron dimension $2$. Neither $\one$ nor $J$ occurs in it, since both induce the unit of $\E$. Since all other simples have dimension greater than one, the underlying object $X$ is simple. The action of $J$ gives $J\otimes X\cong X$, so $\one$ and $J$ both occur in $X\otimes X^*$.

Tensoring with $V=X_{100}$ adds or removes one box in the rectangle \cite[\S4]{ORS}. Both operations are possible for $X$. Hence
\[
 \dim_\CC\Hom(V^{\otimes2},X\otimes X^*)=\dim_\CC\End(V\otimes X)\geq2 .
\]
Since $V^{\otimes2}\cong\one\oplus X_{200}\oplus X_{110}$, some two-box object $Y$ occurs in $X\otimes X^*$. So does $J\otimes Y$, which has ten boxes. Both are noninvertible. Together with $\one$ and $J$ they give $\fp(X\otimes X^*)>4$, a contradiction.

Since $\G$ also has no nontrivial invertible objects \cite[Ex.~3.3.2]{ScoG}, neither does $\D$. By nondegeneracy and \cite[Lem.~3.31(iii)]{DGNO}, every tensor automorphism of $\id_\D$ is trivial. This proves uniqueness since two pivotal structures differ by such an automorphism.
\end{proof}

\section{The Lagrangian algebra \texorpdfstring{$A$}{A}}
We use two categories of local modules with inverse quadratic forms on $\mathbb Z/4\mathbb Z$.

\subsection{The branching rules}
The adjoint representations give conformal embeddings \cite[\S2.2]{BM}
\[
 (\widehat{\spn}_6)_4\subset(\widehat{\so}_{21})_1,\qquad
 (\widehat{\fg}_2)_4\subset(\widehat{\so}_{14})_1 .
\]
Restriction of the vacuum representations gives connected \'etale algebras $K\in\B$ and $R\in\G$ with
\[
 \B_K^0\simeq\I=\W(\so_{21},1),\qquad
 \G_R^0\simeq\PP=\W(\so_{14},1)
\]
by \cite[\S2.6]{ORS} and \cite[Thm.~3.65]{CKM}. Restriction preserves twists since the Virasoro operators $L_0$ agree under each embedding.

The Ising category $\I$ has simple objects $\one,\psi,\sigma$ of dimensions $1,1,\sqrt2$ and twists $1,-1,t^5$, respectively. We have $\psi^2\cong\one$, $\psi\otimes\sigma\cong\sigma$ and $\sigma^2\cong\one\oplus\psi$. The category $\PP$ is pointed with simple objects $\one,f,s,s^*$ of twists $1,-1,t^{14},t^{14}$ \cite[\S6.1]{RW}. For the positive spherical structure the twist of an invertible object equals the quadratic form $q$ of the braiding \cite[Eq.~(26)]{DGNO}. Thus $q(s^2)=q(s)^4=-1$, so $s^2\cong f$ and $s$ has order four.

\begin{lemma}\label{lem:branches}
The algebra $K$ contains $T$ as a subalgebra. The corresponding algebra $\bar K$ in $\E$ satisfies $\E_{\bar K}^0\simeq\I$. Write $U_0,U_\psi,U_\sigma$ for the underlying objects of $\one,\psi,\sigma$ in $\E$ and $P_i$ for the underlying object of $s^i$ in $\G$. Then
\begin{enumerate}
 \item $U_0,U_\psi,U_\sigma$ are each sums of two distinct simples and have pairwise disjoint supports.
 \item $P_0,P_2$ are each sums of two distinct simples, and $P_1\cong P_3$ is simple. The supports of $P_0,P_2,P_1$ are pairwise disjoint.
\end{enumerate}
\end{lemma}

\begin{proof}
For each restriction let $b$ be its branching matrix with one column for each simple local module. The vacuum algebras have trivial twist and nondegenerate multiplication pairing \cite[Rem.~3.4]{DMNO}. Thus $b$ intertwines the normalized $S$-matrices \cite[Thm.~4.5]{KO}. By symmetry $b^{\mathsf T}b$ commutes with the $S$-matrix of the local modules. Distinct twists give disjoint supports. In particular, for Ising local modules $b^{\mathsf T}b$ is diagonal and hence scalar, since the first row of $S_\I$ has no zero entries.

The spin branching formulas \cite[Eqs.~(6.3) and (6.4)]{FSS} give
\[
 \sigma\longmapsto X_{321}^{\oplus2},\qquad
 s,s^*\longmapsto Y_{\omega_1+\omega_2},
\]
where $Y_{\omega_1+\omega_2}$ is the simple object of $\G$ labeled by the Weyl vector. Thus for $\B_K^0$ the scalar is $4$. By \eqref{eq:h} the only labels with integral conformal weight are $000,310,431,444$. The unit occurs once in $K$, so the other three squared multiplicities sum to $3$. Hence
\[
 K\cong\one\oplus X_{310}\oplus X_{431}\oplus J .
\]
The product $J\otimes J\to\one$ is nonzero by nondegeneracy of the pairing, giving $T\subset K$. Taking local modules in two steps gives $\E_{\bar K}^0\simeq\B_K^0$ \cite[\S3.6]{DMNO}.

The four summands of $K$ form two free $J$-orbits. Each orbit gives one simple $T$-module, since $\dim_\CC\End_{\B_T}(X\otimes T)=1+\dim_\CC\Hom_\B(X,J\otimes X)$ by adjunction. Thus $U_0=\bar K$ has two distinct simple summands. The twist of $\bar K$ is trivial, so the same argument for $\E_{\bar K}^0$ gives $b^{\mathsf T}b=2I_3$. This proves (1).

For $\PP$ the first row of $S_\PP$ is constant and the vacuum column of $b$ is orthogonal to the other three. Comparing first rows in $S_\PP b^{\mathsf T}b=b^{\mathsf T}b S_\PP$ shows that all column sums of $b^{\mathsf T}b$ are equal. The two identical spin columns give column sum $2$. Hence the vacuum and vector columns each have squared length $2$, proving (2).
\end{proof}

\subsection{The four terms of the algebra}
The local modules over $\bar K^\gamma\boxtimes\bar K$ in $\E^\gamma\boxtimes\E^\rev$ form $\I^\gamma\boxtimes\I^\rev$. We apply $\gamma$ also to the algebras and module actions. This preserves multiplicities. The transported dimension and twist of $\sigma^\gamma$ are $\gamma(t^2+t^{-2})=-\sqrt2$ and $t^{15}$.

To compute the quadratic form of the braiding we use the positive spherical structure on $\I^\gamma$. By the Ising fusion rules, acting by $-1$ on $\sigma^\gamma$ and by $1$ on $\one,\psi^\gamma$ defines a tensor automorphism of $\id_{\I^\gamma}$. Composing the transported pivotal structure with it gives $\sigma^\gamma$ dimension $\sqrt2$ and twist $-t^{15}=t^7$. By Lemma~\ref{lem:unique} this change does not extend to $\E^\gamma$.

Put $g=\psi^\gamma\boxtimes\psi$. It has order two and twist $1$, so $H=\one\oplus g$ is the regular algebra of a Tannakian subcategory. Consider
\[
 \Q=(\I^\gamma\boxtimes\I^\rev)_H^0 .
\]
A simple object centralizes $g$ precisely when tensoring it with $g$ preserves its twist. This gives two free orbits and one fixed point. The free orbits induce simple local modules. For the fixed point $\sigma^\gamma\boxtimes\sigma$ the induced module has endomorphism algebra of dimension two by adjunction. It therefore splits into two distinct simples, each with underlying object $\sigma^\gamma\boxtimes\sigma$. Thus the four local modules have underlying objects
\begin{equation}\label{eq:orbits}
\begin{aligned}
 0&\longmapsto(\one\boxtimes\one)\oplus(\psi^\gamma\boxtimes\psi),\\
 2&\longmapsto(\psi^\gamma\boxtimes\one)\oplus(\one\boxtimes\psi),\\
 1,\ 3&\longmapsto\sigma^\gamma\boxtimes\sigma .
\end{aligned}
\end{equation}
Each has Frobenius--Perron dimension one in $\Q$ by \eqref{eq:fp}. These exhaust $\Q$ since $\fp(\Q)=4\cdot4/2^2=4$ \cite[Cor.~3.32]{DMNO}.

For the positive spherical structure either object $x$ in the last row has twist $t^7t^{-5}=t^2$. As $q(x^2)=q(x)^4=-1$, the group is cyclic of order four, with labels as in \eqref{eq:orbits}. Since $t^2t^{14}=1$, the correspondence $i\mapsto s^i$ identifies the quadratic forms of $\Q^\rev$ and $\PP$. It gives a braided equivalence $\Q^\rev\simeq\PP$ by \cite[Prop.~2.41]{DGNO}.

\begin{proof}[Proof of Theorem~\ref{thm:main}]
Lifting $H$ along $\bar K^\gamma\boxtimes\bar K$ gives a connected \'etale algebra in $\E^\gamma\boxtimes\E^\rev$ with local modules $\Q$ \cite[\S3.6]{DMNO}. Pair it with $R\in\G$ using the braid-reversing equivalence just obtained. By \cite[Thm.~2.5]{ORS} this gives a Lagrangian algebra $A$ in $\D$. The pairing uses only the braidings. It matches the dual of $i$ with $s^i$. Put $W_{ij}=U_i^\gamma\boxtimes U_j$. By \eqref{eq:orbits},
\begin{equation}\label{eq:A}
\begin{aligned}
 A\cong{}& (W_{00}\oplus W_{\psi\psi})\boxtimes P_0\\
 &{}\oplus (W_{\psi0}\oplus W_{0\psi})\boxtimes P_2\\
 &{}\oplus W_{\sigma\sigma}\boxtimes P_1\oplus W_{\sigma\sigma}\boxtimes P_3 .
\end{aligned}
\end{equation}

By Lemma~\ref{lem:branches} the two even terms give $32$ distinct simples of multiplicity one. The odd terms are isomorphic and give four further simples of multiplicity two. Thus Proposition~\ref{prop:obstruction} gives
\[
 \rk(\D_A)=\dim_\CC\End_\D(A)=32+4\cdot2^2=48 .
\]

Put $a=\fp(\bar K)$ and $b=\fp(R)$. By \eqref{eq:fp} the positive dimensions of $U_0,U_\psi,U_\sigma$ are $a,a,\sqrt2\,a$, respectively, and each $P_i$ has dimension $b$. For the unique pivotal structure $j$ of $\D$ we must use the transported dimension in the first factor. Each even term of \eqref{eq:A} has dimension $2\gamma(a)ab$ and each odd term has dimension $\gamma(\sqrt2\,a)\sqrt2\,ab=-2\gamma(a)ab$. Hence
\[
 d_j(A)=\gamma(a)ab(2+2-2-2)=0 .
\]
By Proposition~\ref{prop:obstruction}, a pivotal structure on $\D_A$ would induce a pivotal structure on $\D$ giving $A$ strictly positive dimension. Since $j$ is unique, this is impossible.
\end{proof}

\end{document}